\documentclass[11pt,reqno,a4paper]{amsart}
\usepackage[margin=28mm,headheight=14pt]{geometry}
\usepackage{amsmath,amssymb,mathtools,microtype}
\usepackage[dvipsnames]{xcolor}
\usepackage{verbatim}
\usepackage[colorlinks=true,linkcolor=MidnightBlue,citecolor=MidnightBlue,
urlcolor=MidnightBlue,pdftitle={Presenting a simple proof of the KLS theorem via the moment map}]{hyperref}
\newcommand{\E}{\mathbb E}
\newcommand{\R}{\mathbb R}
\newcommand{\ip}[2]{\langle #1,#2\rangle}
\newcommand{\norm}[1]{\lVert #1\rVert}
\newcommand{\normtwo}[1]{\lVert #1\rVert_2}
\newcommand{\arx}[1]{\href{https://arxiv.org/abs/#1}{arXiv:#1}}
\DeclareMathOperator{\Var}{Var}
\DeclareMathOperator{\tr}{tr}
\newtheorem{theorem}{Theorem}
\newtheorem{lemma}[theorem]{Lemma}
\newtheorem{proposition}[theorem]{Proposition}
\newtheorem{remark}[theorem]{Remark}

\newtheorem*{conjecture}{Conjecture}

\newcommand{\Ric}{\mathrm{Ric}}
\newcommand{\cE}{\mathcal E}
\newcommand{\op}{\mathrm{op}}
\newcommand{\Id}{\mathrm{Id}}
\newcommand{\cp}{C_{\mathrm{Poi}}}
\title[Presenting a simple proof of the KLS theorem via the moment map]{Presenting a simple proof of the KLS theorem\\ via the moment map}
\date{}
\makeatletter
\g@addto@macro\@marginparreset{\footnotesize\raggedright}
\makeatother

\author[Emanuel Milman]{Emanuel Milman}

\thanks{Department of Mathematics, Technion -- Israel Institute of Technology, Haifa, Israel. Email: emilman@tx.technion.ac.il.\\
The research leading to these results is part of a project that has received funding from the European Research Council (ERC) under the European Union's Horizon 2020 research and innovation programme (grant agreement No 101001677).}

\begin{document}
\begin{abstract}
We present a short proof of the KLS Theorem using the moment map method, found by ChatGPT-6.3 after being prompted by the author. The proof only involves Bochner identities and $L^2$ arguments. The main idea is that in order to isolate the contribution of the Stein kernel separately in every direction, one has to apply the usual technique to symmetric matrix fields instead of just vector fields.
\end{abstract}
\maketitle

\section{Introduction}

Let $\mu = \exp(-V(x)) dx$ denote a probability measure on $\R^n$ having log-concave density, meaning that $V : \R^n \rightarrow \R \cup \{+\infty\}$ is convex. Its Poincar\'e constant $\cp(\mu)$ is defined as the optimal constant in the following inequality
\[
\Var_\mu(f) \leq \cp(\mu) \int |\nabla f|^2 d\mu ,
\]
for all (say smooth and Lipschitz) test functions $f : \R^n \rightarrow \R$. Let $\Sigma=\textrm{Cov}(\mu)$ denote the covariance matrix of $\mu$. By testing linear functions above, we clearly have that $\norm{\Sigma}_{op} \leq \cp(\mu)$. One equivalent formulation of the Kannan--Lov\'asz--Simonovits (KLS) conjecture \cite{KLS} asks whether the reverse inequality also holds, up to a dimension-independent constant $C>1$ (see e.g.~\cite{EMilmanInventiones,LehecKlartagSurvey} for various equivalent formulations). In other words, the conjecture asserts that the Poincar\'e inequality is essentially saturated by linear functions. By applying an affine transformation, it is enough to establish the conjecture in isotropic position, namely when the barycenter of $\mu$ is at the origin and $\Sigma = \Id$. 

Very recently, the KLS conjecture has been resolved by several groups of authors \cite{BKL,BK,SZ} using rather different approaches (see these works for the long history of progress; a partial list includes \cite{KLS,GuedonMilman,LeeVempala,Chen,LehecKlartagPolyLog,KlartagLog,Letwin}). The original proofs were very long and complicated, but even more recent approaches have simplified them considerably \cite{BKL-new,Abuya}. Our aim in this note is to provide a self-contained and simple proof of the KLS theorem using the moment-map method, which has been so successful in resolving the sharp thin-shell conjecture \cite{CK} and also log-Brunn--Minkowski conjecture \cite{OpenAILogBM} (see also \cite{KippMilman} for a variant using Gaussian transport which gives a simple proof of the Slicing problem). We find important value in better understanding and systematically developing a framework which can be used to study multiple properties of log-concave measures, similarly to the role played by Eldan's Stochastic Localization \cite{Eldan} over the past decade. 

\begin{theorem}\label{main}
Let $\mu$ be an isotropic log-concave probability measure on $\R^n$. Then
\[
 \cp(\mu) \leq 161 .
 \]
\end{theorem}

Our proof does not use any stochastic localization, multivariate approximations, higher-order derivatives of test functions, regularization lemmas, or suspension to higher dimension, as in some of the original approaches. Nor does it use any probabilistic arguments as in some of the recent simplified versions. The proof has a Riemannian geometric flavor, only using Bochner formulas for appropriate connections defined via the moment map. As a consequence, we also answer a question that we've learned from Pierre Bizeul, which has been left open in the literature --- we obtain a universal bound on the full second moment of the corresponding Stein kernel $\tau = D^2 \varphi$ on the moment-map source space $(\R^n,\nu = \exp(-\varphi(z)) dz)$:
\[
\E_\nu \tau^2\preceq 161\, \Id . 
\]
The sharp bound $\E_\nu \tr(\tau^2) \leq 2 n$ was obtained by Chen and Klartag \cite{CK}.

\subsection{The main idea}

We use the moment map representation of Cordero-Erausquin and Klartag
\cite[Theorem 2]{CEK}, given by
\[
 d\nu(z)=e^{-\varphi(z)}\,dz,\qquad T=\nabla\varphi,\qquad
 T_\#\nu=\mu,\qquad \tau=D^2\varphi.
\]
The Stein kernel on the target is $\tau\circ T^{-1}$, by Fathi's
identification \cite[Theorem 2.3]{F}. Put the Riemannian metric $g=\tau$ on the source, and write
$\E=\E_\nu$. The corresponding weighted Laplacian and Dirichlet form are (note our sign convention):
\[
 L=-\operatorname{div}_\nu(\tau^{-1}\nabla_z),\qquad
 \cE(f)=\E|\nabla_g f|_g^2=\E\ip{f}{Lf}.
\]
This approach has its roots in the works of Kolesnikov and Klartag \cite{K,KlartagMM,KK} (see also \cite{KM}). 
For vector and matrix fields $L$ acts componentwise and $\cE$ is summed
over the entries. We use $|\cdot|$ for Euclidean and Hilbert--Schmidt
norms and $\normtwo{\cdot}$ for their $L^2(\nu)$ norms.

For a test function $h$, we would like to control $\E|\nabla_z h|^2$ by $\E(Lh)^2$. This is easy for $\E|\nabla_g h|^2_g$ in place of $\E|\nabla_z h|^2$, but unfortunately the comparison $|\nabla_z h|^2\le\|\tau\|_{\op}|\nabla_g h|_g^2$ can
already cost an order of $\log n$. Indeed, when $\mu$ is the product of centered exponentials, $\tau$ is
diagonal with independent standard exponential entries. Taking $h=T_1$,
the expectation on the left is $2$ while that on the right is at
least $\sum_{k=1}^n 1/k$. We therefore need to separate the different eigendirections of $\tau$, which leads us to consider not only vector fields, but also fields of symmetric matrices. The following is the main new ingredient in this note. 

\begin{proposition}[Key Inequality]
Under the regularity assumptions of Section \ref{sec:prelim}, it holds
for $\lambda = 80$ and $\alpha = 1/8$ that
\begin{equation}\label{mult}
 \E\tr(\tau F^2)\le \lambda(\cE(F)+\alpha\normtwo{F}^2 ) 
\end{equation}
for all symmetric $n \times n$ matrix fields $F$ in the form domain.
\end{proposition}

We will apply this to $F$ which is the square root of the sum of the squares of the derivatives of a symmetric matrix field $G$. We have $\normtwo{F}^2 = \cE(G)$, and a Kato-type inequality relates $\cE(F)$ to the squared norm of the entrywise Riemannian Hessians of $G$. In turn, these second derivatives are controlled by $\normtwo{LG}^2 - \frac{1}{2} \cE(G)$ by a standard Bochner inequality, where the crucial $-\frac{1}{2} \cE(G)$ term is due to the fact that $\Ric_{g,\nu} \geq \frac{1}{2} g$. Since $\alpha < \frac{1}{2}$, the total contribution of $\cE(G)$ will be negative, and so can be discarded, resulting in exactly the type of bound that we need. To apply this bound to vector fields, we will simply embed a vector field as the first row and column of $G$, with zeros everywhere else, losing in the process an inconsequential factor of $2$ in our estimates.

\subsection{AI Declaration}

Using by-now standard arguments in the moment map framework, it is not too difficult to show that $\E \exp(\norm{\tau}_{op}/2) \leq C n$ and in particular $\E \norm{\tau}_{op} \leq C' + 2 \log n$, which is the right order of magnitude for products of exponentials. This recovers Klartag's previous bound \cite[Theorem~1.2 and (1.4)]{KlartagLog} $\cp(\mu) \leq C \log n$, but this is where the author got seriously stuck. ChatGPT-6.3, a true mathematical beast, found the argument we present in this note within minutes. The author's only contribution was to press it to find a proof using specifically the moment map, building upon his prior failed attempts, and to push it to simplify the argument further and further until reaching the present form. The author's job was then relegated to presenting the argument in an understandable and fluent manner, a true sign of the times. 

I will not insult the reader's intelligence by claiming full responsibility for the proof (as compensation, \href{https://www.youtube.com/watch?v=hQMAYZJ_4bo&list=RDhQMAYZJ_4bo&start_radio=1}{let me try to offer some ironic amusement}). I did however carefully inspect, on a formal level, the wonderful argument found by ChatGPT, clarified and rewrote it as best I could, leaving the technicalities to my eloquent superior. 

\subsection{Acknowledgments}

I thank Pierre Bizeul for illuminating explanations regarding the solution to the KLS conjecture by Bizeul--Klartag--Lehec \cite{BKL-new}.

\section{Regularity and notation} \label{sec:prelim}

We will assume throughout that $\mu=e^{-V(x)}dx$ on $\R^n$ is isotropic,
where $V$ is smooth and $0<m  \Id \preceq D^2V\preceq M \Id$; this assumption will be disposed of in Appendix~\ref{limits}.
Then $M^{-1} \Id\preceq\tau\preceq m^{-1} \Id$ by
\cite[Proposition 4.4(3)--(4)]{FM}. The upper bound makes $\nabla\varphi$
Lipschitz in the interior of the source domain. A proper domain would
give finite limits of $\varphi$ on its boundary, contradicting essential
continuity. Thus the domain is all of $\R^n$. Interior Monge--Amp\`ere
regularity gives smoothness, and the lower bound makes $T$ a global
diffeomorphism.
The constants $m,M$ do not enter any of the estimates.

We take the nonnegative self-adjoint realization of $L$.
Smooth compactly supported functions form a graph core. Indeed,
a function in $L^2(\nu)$ orthogonal to $(\Id+L)C_c^\infty$ is smooth
by local elliptic regularity and solves $(\Id+L)u=0$. Testing against
$\chi_r^2u$ for standard cutoffs on $B_{2r}$ gives
$\normtwo{\chi_r u}^2\le \E [u^2|\nabla_g\chi_r|_g^2]\to0$
by uniform ellipticity. The form domain is the usual
weighted $W^{1,2}(\nu)$ by uniform ellipticity.

Recall that the Riemannian metric $g$ is defined as $\tau = D^2 \varphi$ on the source space $(\R^n,\nu = \exp(-\varphi) dz)$. 
Integration by parts and isotropy give
$\E\tau=\E (T \otimes T) = \E_\mu (x \otimes x) = \Id$.

On a general Riemannian manifold $(M,g)$ with Levi-Civita connection $\nabla$,  we use the convention that $\nabla f = g^{-1} df$ denotes the Riemannian gradient of a scalar function $f$, and $\nabla^2 f = \nabla df$ denotes the corresponding Riemannian Hessian (the former is 1-contravariant while the latter is 2-covariant). 
For a (contravariant) vector $v$ we write $|v|^2_g = g(v,v) = \ip{\tau v}{v}$, and for a $2$-covariant tensor $C$ we write $|C|_g^2 = \tr(\tau^{-1} C \tau^{-1} C^T)$.  We also write $D_i$ for differentiation along a local $g$-orthonormal frame $\{e_i\}$,
entry by entry in a fixed Euclidean basis of the range.

\section{Bochner and transport identities}\label{sec:bochner}

For $\eta=e^{-U}dy$ on $\R^n$ and a smooth vector field $Y$, the
classical Bochner identity
\begin{equation} \label{flat}
 \operatorname{div}_\eta(D_Y Y)-Y(\operatorname{div}_\eta Y)
 =\tr\big((DY)^2\big)+D^2U(Y,Y)
\end{equation}
follows by differentiation, as the second derivatives of $Y$ and the
first derivatives of $U$ cancel. Here $D$ is the flat connection in the
$y$-coordinates and $\operatorname{div}_\eta Y=\tr(DY)-dU(Y)$. 
For $Y=\nabla f$ one recovers the usual formula since
$D_Y Y=\tfrac12\nabla|\nabla f|^2$.
On a general weighted Riemannian manifold $(M,g,\eta = \exp(-U) d\textrm{vol}_g)$ with Levi-Civita connection $\nabla$, $D^2 U$ above is replaced by $\Ric_{g,\eta} = \Ric_g + \nabla^2 U$. 

On the source space let $D^-$ and $D^+$ be the flat connections in the
coordinates $z$ and $x=T(z)$, respectively. In other words, $D^- = D_z$ is the usual flat connection on the source space, and $D^+$ is the pull-back of the flat connection on the target space $D_x$, or equivalently, the Levi-Civita connection for the metric $\tau^2$, the pull-back of the Euclidean metric via $T$.  Since $D_zT=\tau$,
\[
 D^+_X Y=\tau^{-1}D^-_X(\tau Y)
        =D^-_X Y+g^{-1}D_z^3\varphi(X,Y,\cdot).
\]
In particular, $Xg(Y,Z)=g(D^-_X Y,Z)+g(Y,D^+_X Z)$, so the two
connections are dual with respect to $g$. Their average is torsion-free
and compatible with the metric $g$ (i.e.~$g$-parallel), hence is the Levi-Civita connection $\nabla^g$.
Thus
\[
 D^\pm_X Y=\nabla^g_X Y\ \pm\ \tfrac12 g^{-1}D_z^3\varphi(X,Y,\cdot).
\]

For a smooth function $h$ set 
\[
 Y=\nabla_g h=\tau^{-1} D_z h,\qquad
 A=\nabla^2_g h,\qquad B=\tfrac12 D_z^3\varphi(Y,\cdot,\cdot).
\]
Then $g(D^\pm_X Y,Z)=(A\pm B)(X,Z)$. In particular,
$A+B=D_z^2h$ since $\tau Y= D_z h$. Since
$X\mapsto D^\pm_X Y$ is $g$-self-adjoint, $\tr((D^\pm Y)^2)=|A\pm B|_g^2$. 

The measure $\nu$ has density $e^{-V(x)}$ in the $x$-coordinates
and $e^{-\varphi(z)}$ in the $z$-coordinates. The corresponding
flat Hessians of the potentials, written in the $z$-coordinates, are
$P=\tau D^2V(T)\tau \succeq 0$ and $g=D_z^2\varphi \succ 0$, respectively.
Since $\operatorname{div}_\nu Y=-Lh$, applying \eqref{flat} in each chart gives
\begin{align}
\operatorname{div}_\nu(D^-_Y Y)+g(Y,\nabla_g Lh)
 &=|A-B|_g^2+g(Y,Y),  \label{bochminus} \\
 \operatorname{div}_\nu(D^+_Y Y)+g(Y,\nabla_g Lh)
 &=|A+B|_g^2+P(Y,Y).  \label{bochplus}
 \end{align}

To average these identities, observe that
\[
 \tfrac12(D^-_Y Y+D^+_Y Y)=\nabla^g_Y Y
      =\tfrac12\nabla_g|\nabla_g h|_g^2,\qquad
 |B|_g^2=\tfrac14 Q(Y,Y),
\]
where $Q =(\tr(\tau^{-1}\partial_j\tau\,\tau^{-1}\partial_k\tau))_{jk} \succeq 0$. Note that the symmetry of $D^3_z\varphi$ gives the coordinate-free representation $Q=\sum_i (D_i\tau)\tau^{-1}(D_i\tau)$ since $d\tau[e_i] \theta=d\tau[\theta] e_i$ and $\sum_i e_ i \otimes e_i=\tau^{-1}$. 
By the parallelogram identity the average is therefore
\begin{align} \nonumber
 -\tfrac12 L|\nabla_g h|_g^2+g(\nabla_g h,\nabla_g Lh)
 & =|A|_g^2 + |B|_g^2 + \frac{1}{2} (P+g)(\nabla_g h,\nabla_g h) \\
\label{bochaverage}  & = |\nabla^2_g h|_g^2+ (\tfrac12 g+\tfrac12 P+\tfrac14 Q)(\nabla_g h,\nabla_g h) . \end{align}
This is precisely the weighted Riemannian Bochner formula for $(\R^n,g,\nu)$, verifying in particular that
\[
                 \Ric_{g,\nu}=\tfrac12 g+\tfrac12 P+\tfrac14 Q,
\]
as first computed by Kolesnikov \cite[Corollary 4.2]{K}. 
\medskip

We summarize what we need for the sequel as follows:

\begin{lemma}
For every $h\in C_c^\infty(\R^n)$ we have
\begin{align}
 \Var_\nu(h)\le\cE(h) &\le\normtwo{Lh}^2  , 
 \label{gap}\\
 \E |D_z^2 h|^2_g 
  & \le\normtwo{Lh}^2,   \label{integratedplus}\\
  \E|\nabla^2_g h|_g^2+\tfrac12\cE(h)
  & \le\normtwo{Lh}^2.   \label{bochner}
\end{align}
\end{lemma}

\begin{proof}
Integrate \eqref{bochminus}, \eqref{bochplus} and \eqref{bochaverage} to obtain the second inequality in \eqref{gap}, \eqref{integratedplus} and \eqref{bochner}, respectively. Indeed, the divergence
terms integrate to zero and $\E g(\nabla_g h,\nabla_g Lh)=\normtwo{Lh}^2$.
Since $P, Q \succeq 0$ and $|A-B|_g^2 \geq 0$, we may discard those terms, and in \eqref{integratedplus} use $A+B=D_z^2h$. 
The first inequality in \eqref{gap} is obtained from the second one by a standard duality argument. 
\end{proof}

\begin{remark} \label{rem:BL}
Since $C_c^\infty(\R^n)$ forms a graph core, all three
inequalities \eqref{gap}--\eqref{bochner} extend to the
operator domain, by applying them to differences of
approximating functions.
 The first inequality in \eqref{gap} is precisely the (Euclidean) Brascamp--Lieb inequality for $(\R^n,\nu)$  (as $\tau = D^2_z \varphi$), and extends to the entire form domain. 
Note that $LT_j=T_j$, and so it follows from \eqref{gap} that the spectral gap of $L$ is precisely $1$. 
\end{remark}

We will also need the following moment-map transport identity:
\begin{align}
 \tau-L\tau = P + Q  ,\label{transport}
\end{align}
which can be verified by differentiating
twice the logarithm of the change-of-variables formula,
$\log\det\tau=V(T)-\varphi$, as in \cite[Lemma~3.1]{CK}. Alternatively, we may simply apply \eqref{bochplus} to the
eigenfunctions $h=\ip{T}{\theta}$, $\theta\in\R^n$. Indeed, $Lh=h$
and $Y=\nabla_g h\equiv\theta$. Hence $D^-Y=0$ and $A=B$, so
\[
 D^+_Y Y=2\nabla^g_Y Y=\nabla_g\big(\tau(\theta,\theta)\big),
 \qquad |A+B|_g^2=4|B|_g^2=Q(\theta,\theta).
\]
Thus \eqref{bochplus} reads $(\tau-L\tau)(\theta,\theta)=(P+Q)(\theta,\theta)$.

\section{Proof given Key Inequality}

\subsection{Matrix fields}

We will need the following linear-algebra lemma, whose proof is deferred to Appendix \ref{app:Kato}. In its infinitesimal form which we will use below, it can be seen as a matrix-valued version of Kato's inequality $|\nabla |\nabla f|| \leq |\nabla^2 f|$. 

\begin{lemma}\label{kato}
Let $(X_i)$ and $(Y_i)$ be two finite families of real symmetric
$n\times n$ matrices. Denote $U=(\sum_i X_i^2)^{1/2}$ and $W=(\sum_i Y_i^2)^{1/2}$. 
Then
\begin{equation}\label{exact}
 |U-W|^2 \le \sum_i |X_i-Y_i|^2 .
\end{equation}
\end{lemma}

For a symmetric matrix field $G$ put
\[
 F=\left(\sum_i(D_i G)^2\right)^{1/2}. \]
Note that the sum defining $F^2$ is independent of the choice of $g$-orthonormal frame $\{e_i\}$. 
 For smooth $G$, Lemma~\ref{kato} implies
that $F$ is locally Lipschitz. At a point of differentiability take
a normal frame (such that $\nabla^g_{e_j} e_i = 0$) and hence $\nabla^2_g G(e_j,e_i) = D_j (D_i G)$. 
Applying \eqref{exact} to difference quotients
in the direction $e_j$, we obtain
\[
 |D_j F|^2\le\sum_i|D_j(D_i G)|^2
          =\sum_{i,k,l}|\nabla_g^2 G_{kl}(e_j,e_i)|^2 .
\]
Summing in $j$, integrating and applying the Bochner estimate \eqref{bochner} entrywise, we get
\[
 \cE(F)\le\sum_{k,l}\E|\nabla_g^2 G_{kl}|_g^2
       \le\normtwo{L G}^2-\tfrac12\cE(G).
\]
We also have
\[
\normtwo F^2=\cE(G) \quad,\quad\E\tr(\tau F^2) = \sum_i\E\tr\big(\tau(D_i G)^2\big) =: \cE_\tau(G) .
\]
Consequently, for any $\lambda,\alpha$ for which the Key Inequality \eqref{mult} holds, we have
\begin{equation}\label{lift}
 \cE_\tau(G)\le \lambda(\normtwo{L G}^2+(\alpha-1/2)\cE(G)) .
\end{equation}
This holds first for smooth compactly supported $G$ and hence by graph approximation for all symmetric $G$
in the operator domain, since $\tau$ is bounded. Whenever $\alpha \leq 1/2$, we may further discard the second term above.

\subsection{Vector fields}

For a smooth compactly supported vector field $u\colon\R^n\to\R^n$,
let $G$ be the symmetric matrix field given by $G_{1j}=G_{j1}=u_j$
and $G_{jk}=0$ for $j,k\ge2$. Since $\cE_\tau(G)$ is the sum of
the weighted energies of its columns and the first column is $u$,
\eqref{lift} gives
\begin{equation}\label{vec}
 \sum_i\E\ip{\tau D_i u}{D_i u}
 \le\cE_\tau(G)\le\lambda\normtwo{LG}^2
 \le 2\lambda\normtwo{Lu}^2  .
\end{equation}
Here we used $\normtwo{LG}^2=2\normtwo{Lu}^2-\normtwo{Lu_1}^2$. 

By duality, every covector field $v \colon\R^n\to\R^n$ in the form domain satisfies
\begin{equation}\label{dual}
 \normtwo{v-\E v}^2\le 2\lambda \,\sum_i\E\ip{\tau^{-1}D_i v}{D_i v} = 2\lambda  \, \E |D_z v|_g^2 
\end{equation}
(note that $D_z v$ is $2$-covariant). 
Indeed, for any $u\in C_c^\infty(\R^n;\R^n)$,
integration by parts, Cauchy--Schwarz and \eqref{vec} give
\begin{align*}
 |\E\ip{v}{Lu}|^2
 &= |\sum_i\E\ip{D_i v}{D_i u} |^2\\[-3pt]
 &\le \sum_i\E\ip{\tau D_i u}{D_i u}
       \sum_i\E\ip{\tau^{-1}D_i v}{D_i v}
 \le 2\lambda\normtwo{Lu}^2\,\E|D_zv|_g^2 .
\end{align*}
By self-adjointness and \eqref{gap}, the closure of the range of $L$
is $(\ker L)^\perp$, the space of centered fields. By the core assertion
we may therefore choose $u_k\in C_c^\infty(\R^n;\R^n)$ such that
$Lu_k\to v-\E v$ in $L^2(\nu)$. Taking $u=u_k$ and passing to the limit
gives \eqref{dual} after cancelling $\normtwo{v-\E v}^2$ when nonzero.

We now take the vector field $v=D_z h$ for $h\in C_c^\infty(\R^n)$ (which we trivially identify with its covariant counterpart $d_z h$). Combining
\eqref{dual} with \eqref{integratedplus} gives
\begin{equation}\label{target}
 \normtwo{v-\E v}^2
 \le 2\lambda \,\E |D_z^2 h|_g^2 
 \le 2\lambda \,\normtwo{Lh}^2 .
\end{equation}
Also $\E v= \E[D_z h] = \E[h T] = \E[ (h-\E h) T]$. By isotropy, the functions $T_i$ are orthonormal on $L^2(\nu)$, and so by Bessel's inequality
and \eqref{gap}, 
\[
|\E v|^2 = \sum_{i=1}^n (\E[ (h-\E h) T_i])^2 \leq  \Var_\nu h \le\normtwo{Lh}^2.
\]
 Altogether we conclude that
\begin{equation}\label{poisson}
           \E|D_z h|^2 =  \normtwo{v}^2  = \normtwo{v-\E v}^2 + |\E v|^2 \le (2\lambda+1) \,\E(Lh)^2.
\end{equation}
This extends to the operator domain by the core assertion.
Taking $h=\ip{T}{\theta}$ and using $L h = h$ and isotropy $\E [T \otimes T] = \Id$, we obtain in passing that
\[
 \E \tau^2\preceq (2\lambda+1) \Id .
 \]
Finally, for a smooth target function $f$ of compact support, solve
$Lh=(f-\E_\mu f)\circ T$. By the chain rule
$D_z(f\circ T)=\tau D_x f(T)$, so
\[
 \Var_\mu f= \E (Lh)^2 = \E ((f\circ T)  Lh) = \E\ip{D_x f(T)}{D_z h}
 \le\big(\E_\mu|D_x f|^2\big)^{1/2}
             \big((2\lambda+1)\,\Var_\mu f\big)^{1/2},
\]
proving that $\cp(\mu) \leq 2\lambda+1$. 

\smallskip
In the next section, we will show that the Key Inequality \eqref{mult}  holds with $\lambda = 80$ and $\alpha =1/8 \leq 1/2$, establishing the asserted bound of $161$ for both $\cp(\mu)$ and $\E \tau^2$.

\begin{conjecture}
We conjecture that for any smooth compactly supported covector field $v : \R^n \rightarrow \R^n$, 
\[
\normtwo{v-\E v}^2\le 4 \, \E |D_z v|_g^2 ,
\]
which would be best possible, as easily verified for $\mu$ which is the product of centered exponentials. Repeating the argument above, 
this would yield $\cp(\mu) \le 5$. As we've learned from Pierre Bizeul, this would be the best possible dimension-independent bound, since it is possible to construct a sequence of isotropic log-concave measures $\mu_n$ on $\R^n$ with $\sup_n \cp(\mu_n) = 5$. 
\end{conjecture}

\section{Proof of the Key Inequality}\label{heat}

Write $\ip{F}{G}_2=\E\tr(F^TG)$, $\bar F=\E F$ and $F^\circ=F-\bar F$.
For symmetric matrices $A,B$, denote their symmetric product by
\[
             A\ast B:=\tfrac12(AB+BA).
\]
Thus for symmetric matrix fields $F,G$ we have
\begin{equation} \label{eq:self-adjoint}
\ip{\tau\ast F}{G}_2=\ip{\tau F}{G}_2=\ip{F}{\tau\ast G}_2 .
\end{equation}
Fix $0<\alpha<1/2$ and let $\lambda$ be the optimal constant in
\eqref{mult}. Since $\E\tau=\Id$ and $\tau$ is bounded,
$1/\alpha\le\lambda<\infty$.

\subsection*{A variance estimate}
We claim that for any symmetric $F$ in the operator domain,
\begin{equation}\label{fluct}
 \normtwo{\left(\lambda^{-1}(\tau\ast F)+(\tfrac12-\alpha)F\right)^\circ}^2
 \le \normtwo{LF}^2+\lambda^{-1}\ip{\tau\ast F}{F}_2.
\end{equation}
Indeed, for smooth compactly supported symmetric fields $F,G$,
integration by parts and an additive Cauchy--Schwarz (namely $2\ip{a}{b} \leq \ip{\tau^{-1} a}{a} + \ip{\tau b}{b}$) give
\[
 2\ip{\tau\ast F}{LG}_2 =2\sum_i\ip{D_i(\tau F)}{D_iG}_2 \le \sum_i\normtwo{\tau^{-1/2}D_i(\tau F)}^2+\cE_\tau(G) .
 \]
 Using the product rule and cyclicity of the trace, we obtain after opening the square and integrating by parts,
 \begin{align*}
 & \sum_i\normtwo{\tau^{-1/2}D_i(\tau F)}^2 = \sum_i \normtwo{\tau^{1/2} D_i F + \tau^{-1/2} (D_i \tau) F}^2 \\[-4pt]
 & = \cE_\tau(F) + 2 \sum_i \ip{D_i \tau}{F D_i F}_2 + \sum_i \ip{(D_i\tau)\tau^{-1}(D_i\tau)}{F^2}_2 \\[-4pt]
 & = \cE_\tau(F) + \sum_i \ip{D_i \tau}{D_i (F^2)}_2 + \ip{Q}{F^2}_2 \\[-4pt]
 & = \cE_\tau(F) + \ip{L \tau}{F^2}_2 + \ip{Q}{F^2}_2 . 
 \end{align*}
 Recalling by the transport identity (\ref{transport}) that $L \tau + Q= \tau - P \preceq\tau$, and since $F^2 \succeq 0$, we conclude that
 \[
 2\ip{\tau\ast F}{LG}_2  \leq \cE_\tau(F)+\cE_\tau(G)+\ip{\tau\ast F}{F}_2 .
\]

Now apply \eqref{lift} to both $F$ and $G$ to upper bound $\cE_\tau(F)+\cE_\tau(G)$. 
Since $\cE(F)+\cE(G)\ge 2\ip{F}{LG}_2$ by $\cE(F-G)\ge0$, we obtain after rearrangement and division by $\lambda$,
\[
 2\left\langle\lambda^{-1}(\tau\ast F)+(\tfrac12-\alpha)F,LG\right\rangle_2
 -\normtwo{LG}^2
 \le \normtwo{LF}^2+\lambda^{-1}\ip{\tau\ast F}{F}_2.
\]
The right hand side is independent of $G$, so we may take the supremum of the left hand side over $G$. 
By the core assertion and \eqref{gap}, $LG$ ranges over a dense
subspace of the centered symmetric fields in $L^2(\nu)$. Hence for
any symmetric $U\in L^2(\nu)$,
\[
 \sup_G\big(2\ip{U}{LG}_2-\normtwo{LG}^2\big)
 =\normtwo{U^\circ}^2-\inf_G\normtwo{U^\circ-LG}^2
 =\normtwo{U^\circ}^2 .
\]
This proves \eqref{fluct}, which extends to the operator domain by
graph approximation.

\subsection*{The extremizer and its mean}
It will be convenient (but not essential) to use that the optimal constant in \eqref{mult} is actually attained. 
Indeed, the form domain embeds compactly in $L^2(\nu)$. Conjugating the Euclidean gradient form
by multiplication by $e^{-\varphi/2}$ gives the Schr\"odinger potential
$|\nabla\varphi|^2/4-\Delta\varphi/2$, which tends to infinity by
uniform ellipticity of $D^2\varphi$. Compactness follows by Rellich on
balls and the resulting tail bound. A maximizing sequence normalized by
$\cE(F)+\alpha\normtwo F^2=1$ thus has a subsequence converging in
$L^2$ to an extremizer, by boundedness of $\tau$ and lower semicontinuity
of the energy.

Let $F$ be such an extremizer. The first variation of \eqref{mult} in symmetric directions gives
\begin{equation}\label{Euler}
                       \tau\ast F=\lambda(LF+\alpha F).
\end{equation}
In particular $F$ is in the operator domain since $\tau\ast F\in L^2(\nu)$.
The shift $\tfrac12-\alpha$ in \eqref{fluct} combines with $\alpha$
in \eqref{Euler} to give precisely $\tfrac12$. Thus \eqref{fluct} gives
\[
 \normtwo{LF}^2+\cE(F)+\tfrac14\normtwo{F^\circ}^2
 =\normtwo{LF+\tfrac12 F^\circ}^2
 \le\normtwo{LF}^2+\cE(F)+\alpha\normtwo F^2 .
\]
Consequently $\tfrac14\normtwo{F^\circ}^2\le\alpha\normtwo F^2$.
Choosing $\alpha=1/8$ gives $\normtwo{F^\circ}\le|\bar F|$.

Applying \eqref{fluct} now to the constant field $\bar F$ gives
$\normtwo{(\tau\ast\bar F)^\circ}^2\le\lambda \ip{\tau \ast \bar F}{\bar F}_2 = \lambda|\bar F|^2$ (since $\E\tau=\Id$).
Applying Cauchy--Schwarz and using both estimates, we obtain
\[
\ip{(\tau\ast\bar F)^\circ}{F^\circ}_2
 \le\sqrt\lambda\,|\bar F|\,\normtwo{F^\circ}
 \le\sqrt\lambda\,|\bar F|^2 .
\]
On the other hand, using $\E \tau = \Id$, (\ref{eq:self-adjoint}) and \eqref{Euler}, we have
\begin{align*}
& \ip{(\tau\ast\bar F)^\circ}{F^\circ}_2 = \ip{\tau\ast\bar F}{F^\circ}_2 = \ip{\tau\ast\bar F}{F - \bar F}_2 = 
\ip{\tau\ast\bar F}{F}_2 - \ip{\tau\ast\bar F}{\bar F}_2 \\
& = \ip{\tau\ast F}{\bar F}_2 - |\bar F|^2 = \lambda \ip{LF + \tfrac{1}{8} F}{\bar F}_2  - |\bar F|^2 = (\tfrac{\lambda}{8} - 1) |\bar F|^2 . 
\end{align*}
As $\bar F\ne0$, we conclude that $\tfrac{\lambda}{8} - 1 \leq \sqrt{\lambda}$, namely $\lambda\le(4+\sqrt{24})^2<80$.

\section{Concluding Remarks}

Using the current approach, one can further improve the bound on $\lambda$ and hence on $\cp(\mu)$, but the resulting estimates are far from optimal. Nevertheless, the moment map method seems to be a useful tool for aiding various other approaches towards the KLS conjecture. For instance, it is possible to drastically simplify the argument from \cite{BK} using the moment map to about 5 pages, yielding a bound of $\cp(\mu) \leq 16$. We leave the details to the interested reader with an AI subscription. We have chosen to present the argument which best fits our personal taste.

\appendix

\section{Proof of matrix-valued Kato Inequality}\label{app:Kato}

\begin{proof}[Proof of Lemma \ref{kato}]
Recall that $U=(\sum_i X_i^2)^{1/2}$ and $W=(\sum_i Y_i^2)^{1/2}$.
Expanding both sides of \eqref{exact}, it suffices to show that
\[
                    \sum_i\tr(X_iY_i)\le\tr(UW).
\]
We may assume that $U,W\succ0$, since we can always append
$X_0=Y_0=\epsilon \Id$ and let $\epsilon\downarrow0$.

Consider the more general quotient
\[
 \rho=\max_{Z\ne0}
 \frac{\sum_i\tr(Z^T X_i Z Y_i)}{\tr(Z^T U Z W)}
\]
over all real matrices $Z$ of the same size. The denominator is
$|U^{1/2}ZW^{1/2}|^2$, so the maximum is attained. By symmetry of
$X_i,Y_i$, differentiating at a maximizer gives 
\[
                        \sum_i X_i Z Y_i=\rho \, U Z W .
\]
Normalize $\|Z\|_{\op}=1$. For any $a,b\in\R^n$, by Cauchy--Schwarz,
\begin{align*}
 |\rho|\,|\ip{Ua}{Z Wb}|
 =|\sum_i\ip{X_i a}{Z Y_i b}|
 \le(\sum_i|X_i a|^2)^{1/2}
      (\sum_i|Y_i b|^2)^{1/2}=|Ua|\,|Wb|.
\end{align*}
Choose $Wb$ to be a unit vector on which $Z$ attains its norm and
$Ua=ZWb$. Hence $|\rho|\le1$, and taking $Z=\Id$ in the quotient
yields the assertion.
\end{proof}

\section{Approximation argument for general measures} \label{limits}

For general $\mu$, convolve with a Gaussian of covariance $\epsilon \Id$,
multiply the resulting density by $e^{-\epsilon|x|^2/2}$, normalize,
and restore isotropy. This gives smooth isotropic laws $\mu_j$
converging to $\mu$ in $W_2$ as $\epsilon=\epsilon_j\downarrow0$.
Indeed, the convolution converges in $W_2$ and its squared norms are
uniformly integrable. Before the affine normalization the new potential
has Hessian between $\epsilon \Id$ and $(\epsilon^{-1}+\epsilon)\Id$, by
log-concavity of the convolution and differentiation of its density.
The Poincar\'e bound passes to the limit on smooth compactly supported
functions and then to locally Lipschitz functions by truncation, cutoff
and mollification. See e.g.~\cite[Appendix C]{BK} for further details. 

It remains to pass the second-moment bound to the moment-map Stein
kernel of $\mu$. Denote the source densities of $\mu_j$ and $\mu$ by
$\rho_j=e^{-\varphi_j}$ and $\rho=e^{-\varphi}$, respectively. Since $W_2(\mu_j,\mu)\to0$, in particular $W_1(\mu_j,\mu)\to0$.
By Bonnet and Rubinstein \cite[Theorem~1.3]{BR}, after translating the
sources we have $\rho_j\to\rho$ in $L^1(\R^n)$. Here we used that
$\inf_{|\theta|=1}\int|\ip{x}{\theta}|\,d\mu(x)>0$ by isotropy and
compactness. Passing to a subsequence, the densities also converge
almost everywhere. By convexity, on $\Omega=\operatorname{int}\{\varphi<\infty\}$
we therefore have $\varphi_j\to\varphi$ locally uniformly and
$T_j=\nabla\varphi_j\to T$ almost everywhere.

Applying \eqref{poisson} to $h=\ip{T_j}{\theta}$ gives
\[
 \int_{\R^n}|H_j\theta|^2\,dz\le161|\theta|^2,\qquad
 H_j=\sqrt{\rho_j}\,D^2\varphi_j .
\]
Summing over an orthonormal basis and passing to a subsequence, we obtain
$H_j\rightharpoonup H$ in $L^2(\R^n,dz)$. Since $1/\sqrt{\rho_j}$
converges locally uniformly on $\Omega$, the distributional limit
of $D^2\varphi_j=H_j/\sqrt{\rho_j}$ there is $D^2\varphi=H/\sqrt\rho$.
Weak lower semicontinuity gives
\[
 \int_\Omega |D^2\varphi\,\theta|^2\,d\nu
 \le \int_{\R^n}|H\theta|^2\,dz\le161|\theta|^2 .
\]

Finally, for $f\in C_c^\infty(\R^n)$ we have
\[
 \int x f(x)\,d\mu_j(x)
 =\int_{\R^n} H_j\sqrt{\rho_j}\,\nabla f(T_j)\,dz .
\]
Since $\sqrt{\rho_j}\to\sqrt\rho$ in $L^2(dz)$ and $\nabla f$ is bounded,
we may replace $\sqrt{\rho_j}$ by $\sqrt\rho$ at a cost of $o(1)$.
Now $\sqrt\rho\,\nabla f(T_j)\to\sqrt\rho\,\nabla f(T)$ strongly in
$L^2(dz)$ by dominated convergence, with the limit extended by zero off
$\Omega$. Hence $\int x f(x)\,d\mu(x)=\E_\nu[\tau\,\nabla f(T)]$.
As $\mu$ has a density, $\nabla\varphi^*$ inverts $T$ almost everywhere,
so $\tau\circ\nabla\varphi^*$ is the asserted Stein kernel.

\end{document}